\documentclass[11pt]{amsart}

\usepackage{amsmath,amsthm,amscd,amsfonts,amssymb}
\usepackage{enumerate,verbatim,newlfont,calc,graphicx,color}
\usepackage[bookmarksnumbered,colorlinks,plainpages]{hyperref}
\usepackage{listings}
\usepackage{doi}
\usepackage{cancel}
\usepackage{cleveref}
\usepackage{tikz}
\usetikzlibrary{positioning,calc,arrows.meta}

\newtheorem{theorem}{Theorem}[section]

\newtheorem{lemma}[theorem]{Lemma}
\newtheorem{proposition}[theorem]{Proposition}

\newtheorem{conjecture}[theorem]{Conjecture}

\newtheorem{definition}[theorem]{Definition}

\newtheorem{remark}[theorem]{Remark}

\def\m{\mathfrak m}

\newcommand{\Ass}{\operatorname{Ass}}

\begin{document}

\author[M. Nasernejad  and  S. Stern]{Mehrdad  Nasernejad$^{*,1,2}$  and   Stephen Stern$^{3}$}
\title[On  the Persistence Conjecture for Non-2-Colorable Clutters]{A Counterexample to the Persistence
 Conjecture for Non-2-Colorable Clutters}

\subjclass[2010]{13F55, 05C65, 05C15, 13A15, 13E05.}
\keywords {Associated prime ideals; Edge ideals; Clutters; Hypergraph coloring; Persistence property.}

\thanks{$^*$Corresponding author}

\thanks{E-mail addresses:  m$\_$nasernejad@yahoo.com  and  sstern2@huskers.unl.edu}  
\maketitle
\enlargethispage{2pt}

\begin{center}
{\it
$^{1}$Univ. Artois, UR 2462, Laboratoire de Math\'{e}matique de  Lens (LML), \\  F-62300 Lens, France \\ 
$^{2}$Universit\'e  Caen Normandie, ENSICAEN, CNRS, Normandie Univ, GREYC UMR  6072, F-14000 Caen,  France\\
$^{3}$Department of Mathematics, University of Nebraska--Lincoln, 203 Avery Hall,
Lincoln, NE 68588, USA
}
\end{center}

\maketitle


\begin{abstract}
 The persistence property for monomial ideals asserts that the sets of
associated prime ideals of successive powers form an ascending chain.
A conjecture proposed by Stern \cite{Stern2023} states that the edge ideal
of every non-$2$-colorable hypergraph satisfies this property. In this
paper, we disprove this conjecture by constructing an explicit
non-$2$-colorable clutter on seven vertices whose edge ideal fails to
satisfy the persistence property.
We also investigate the behavior of non-$2$-colorability under the
expansion operation for clutters. In particular, we establish the
existence of non-$2$-colorable clutters on exactly $n$ vertices, for
every integer $n\geq 7$, whose edge ideals fail to satisfy the
persistence property.
\end{abstract}


\section{Introduction}

Square-free monomial ideals provide a natural bridge between
commutative algebra and combinatorics. Through the correspondence
between square-free monomials and subsets of a finite vertex set,
these ideals encode combinatorial structures such as simplicial
complexes, hypergraphs, and clutters. This correspondence allows
combinatorial properties to be studied using algebraic tools and,
conversely, provides a framework for understanding algebraic
properties of monomial ideals through combinatorial methods. 
Associated prime ideals are fundamental objects in commutative
algebra, providing information about the structure of quotient
rings and the behavior of powers of ideals. Let $R$ be a
commutative Noetherian ring and let $I$ be an ideal of $R$.
We denote by $\Ass_R(R/I)$ the set of associated prime ideals
of $R/I$. A classical theorem of Brodmann \cite{BR} states
that the sets of associated primes of successive powers of
$I$ eventually stabilize. In other words, there exists a
positive integer $k_0$ such that  $\Ass_R(R/I^k)=\Ass_R(R/I^{k_0})$ 
 for all $k\geq k_0.$ While this result describes the asymptotic behavior of
associated primes, it does not necessarily determine how
these sets change from one power to the next.

This observation motivates the study of the monotonicity
of associated prime ideals of successive powers. An ideal
$I$ is said to satisfy the \emph{persistence property} if
 $\Ass_R(R/I^k)\subseteq \Ass_R(R/I^{k+1})$  for  every $k\geq 1.$
 The persistence property has been investigated extensively
for various classes of ideals, particularly monomial ideals; see, for instance,
\cite{MMV,N2} and the references therein. 

In this setting, combinatorial methods often provide a
useful framework for understanding the associated primes
of powers. One important source of such combinatorial structures is
the theory of hypergraphs. Let $\mathcal C$ be a finite
hypergraph with vertex set $V(\mathcal C)$ and edge set
$E(\mathcal C)$. Its associated edge ideal is the
square-free monomial ideal
\[
I(\mathcal C)=
\left(
\prod_{x_i\in F}x_i
\;\middle|\;
F\in E(\mathcal C)
\right)
\subseteq K[x_1,\ldots,x_n].
\]
Consequently, combinatorial properties of $\mathcal C$
can be used to investigate algebraic properties of
$I(\mathcal C)$.

Among these combinatorial properties, colorability plays
a particularly interesting role. A hypergraph $\mathcal C$
is called \emph{$2$-colorable} if its vertex set can be
partitioned into two independent sets. Equivalently, its
vertices can be colored with two colors so that no edge
is monochromatic. A hypergraph that does not admit such
a coloring is called \emph{non-$2$-colorable}. Thus,
non-$2$-colorability expresses a combinatorial obstruction
that may have consequences for the algebraic behavior
of the corresponding edge ideal.

In this context, Stern proposed the following conjecture:

\begin{conjecture}\label{4.95} (\cite[Conjecture 4.95]{Stern2023})
The edge ideal of every non-$2$-colorable hypergraph satisfies the persistence
property.
\end{conjecture}

 This conjecture suggests a connection between the coloring properties
of hypergraphs and the behavior of associated prime
ideals of powers of their edge ideals. In particular,
it raises the question of whether non-$2$-colorability
is sufficient to guarantee the persistence property.

The interplay between graph coloring and the persistence property has a long history. Simis, Vasconcelos, and Villarreal proved that a graph $G$ is bipartite (2-colorable) if and only if its edge ideal $I(G)$ is normally torsion-free (i.e. $\Ass_R(R/I) = \Ass_R(R/I^{k})$ for all $k$) \cite{SVV94}. Later, Francisco, Hà, and Van Tuyl proposed a conjecture on critical graph colorings and showed that it would imply the persistence property for all unmixed square-free monomial ideals of height two, equivalently, cover ideals of finite simple graphs \cite{FHV10}. This conjecture was subsequently disproved by Kaiser, Stehlík, and Škrekovski, who constructed counterexamples, the smallest of which has 12 vertices \cite{KSS14}. In a related direction, Francisco, Hà, and Van Tuyl established a combinatorial characterization of the associated primes of powers of hypergraph cover ideals in terms of critical colorings of induced subhypergraphs of suitable hypergraph expansions \cite{FHV11}. This result provides an important link between hypergraph expansions, coloring theory, and the study of associated primes.

The main purpose of this paper is to show that the
conjecture above is false. We construct an explicit
non-$2$-colorable clutter $\mathcal C$ on seven vertices
whose edge ideal does not satisfy the persistence
property. More precisely, if
$R=K[x_1,\ldots,x_7]$, $\mathfrak{m}=(x_1, \ldots, x_7)$, and
$I=I(\mathcal C)$, we prove that
\[
\mathfrak m\in\Ass(R/I^2)
\qquad\text{but}\qquad
\mathfrak m\notin\Ass(R/I^3),
\]
where $\mathfrak m=(x_1,\ldots,x_7)$ is the homogeneous
maximal ideal of $R$. This establishes a counterexample
to Stern's conjecture, as shown in Section~\ref{Section 3}.

We further investigate the behavior of non-$2$-colorability
under the expansion operation for clutters. We show that
this operation preserves non-$2$-colorability; that is,
every expansion of a non-$2$-colorable clutter is again
non-$2$-colorable
(see Proposition~\ref{Pro.1}).
Combining this result with our seven-vertex construction,
we obtain Theorem~\ref{Th.1}, that there exists non-$2$-colorable clutters with exactly $n$
vertices for every integer $n\geq 7$, whose edge ideals
fail to satisfy the persistence property.
In particular, our construction shows that counterexamples
to Stern's conjecture exist in arbitrarily large numbers
of vertices.

The paper is organized as follows. In Section~\ref{Section 2}, we
introduce the basic terminology and recall the
combinatorial and algebraic notions needed in the sequel.
In Section~\ref{Section 3}, we construct a seven-vertex non-$2$-colorable
clutter and establish that its edge ideal fails the
persistence property, thereby disproving Stern's
conjecture. Finally, in Section~\ref{Section 4}, we study the expansion
operation, prove that it preserves non-$2$-colorability,
and use it to obtain counterexamples with exactly $n$
vertices for every $n\geq 7$.


\section{Preliminaries} \label{Section 2}

Throughout this paper, let $\mathcal{C}$ be a finite hypergraph with
vertex set $V(\mathcal{C})=\{x_1,\ldots,x_n\}$ and edge set
$E(\mathcal{C})$. We begin by recalling some basic terminology from
combinatorics and commutative algebra.

\begin{definition}\em
A \emph{hypergraph} is a pair
$\mathcal{C}=(V(\mathcal{C}),E(\mathcal{C}))$, where
$V(\mathcal{C})$ is a finite set and $E(\mathcal{C})$ is a collection
of subsets of $V(\mathcal{C})$. The elements of
$V(\mathcal{C})$ are called \emph{vertices}, and the elements of
$E(\mathcal{C})$ are called \emph{edges}.

A hypergraph $\mathcal{C}$ is called a \emph{clutter} if no edge
contains another edge; that is, for any distinct
$E,F\in E(\mathcal{C})$, neither $E\subseteq F$ nor $F\subseteq E$.
\end{definition}

\begin{definition}\em
A subset $A\subseteq V(\mathcal{C})$ is called an
\emph{independent set} if it does not contain any edge of
$\mathcal{C}$. An independent set is \emph{maximal} if it is not
properly contained in another independent set.

The maximum cardinality of an independent set of $\mathcal{C}$ is
called the \emph{independence number} of $\mathcal{C}$ and is denoted
by $\alpha(\mathcal{C})$.
\end{definition}

\begin{definition} \em
A subset $A\subseteq V(\mathcal{C})$ is called a
\emph{vertex cover} of $\mathcal{C}$ if
$A\cap E\neq\emptyset$ for every $E\in E(\mathcal{C})$.
A vertex cover is \emph{minimal} if none of its proper subsets is
a vertex cover. We denote the collection of minimal vertex covers
of $\mathcal{C}$ by $\operatorname{MinVC}(\mathcal{C})$.
\end{definition}

\begin{remark}\em
A subset $A\subseteq V(\mathcal{C})$ is independent if and only if
$V(\mathcal{C})\setminus A$ is a vertex cover. Consequently,
$A$ is a maximal independent set if and only if
$V(\mathcal{C})\setminus A$ is a minimal vertex cover.
\end{remark}

\begin{definition}\em
A \emph{2-coloring} of a hypergraph $\mathcal{C}$ is a partition
\[
V(\mathcal{C})=V_1\sqcup V_2
\]
such that no edge of $\mathcal{C}$ is contained entirely in either
$V_1$ or $V_2$. Equivalently, both $V_1$ and $V_2$ are independent
sets.  A hypergraph admitting a 2-coloring is called
\emph{2-colorable}; otherwise, it is called
\emph{non-2-colorable}.
\end{definition}

More generally, a \emph{$k$-coloring} of $\mathcal{C}$ is a map
$c:V(\mathcal{C})\longrightarrow\{1,\ldots,k\}$ 
such that no edge is monochromatic. The minimum integer $k$ for
which such a coloring exists is called the \emph{chromatic number}
of $\mathcal{C}$ and is denoted by $\chi(\mathcal{C})$.
In particular, $\mathcal{C}$ is non-2-colorable if and only if
$\chi(\mathcal{C})\geq 3$.

\medskip

We next recall the algebraic notions that will be used throughout
the paper. Let $K$ be a field and let
$R=K[x_1,\ldots,x_n]$ be a polynomial ring over $K$.
For a subset $F\subseteq V(\mathcal{C})$, write
\[
x_F=\prod_{x_i\in F}x_i.
\]

\begin{definition}\em
The \emph{edge ideal} of $\mathcal{C}$ is the square-free monomial
ideal of $R$ defined by
\[
I(\mathcal{C})=(x_F\mid F\in E(\mathcal{C})).
\]
\end{definition}


\section{A counterexample to Conjecture \ref{4.95}} \label{Section 3}

In this section, we construct a non-$2$-colorable clutter whose edge
ideal does not satisfy the persistence property. More precisely, we
exhibit a clutter $\mathcal C$ such that
\[
\chi(\mathcal C)\geq 3
\]
and
\[
\Ass(R/I(\mathcal C)^2)
\not\subseteq
\Ass(R/I(\mathcal C)^3).
\]
Thus, the construction provides a counterexample to Conjecture~\ref{4.95}.

Throughout this section, let $K$ be a field and set $R=K[x_1,\ldots,x_7]$ and $\mathfrak{m}=(x_1, \ldots, x_7).$ For brevity, if
$A=\{i_1,\ldots,i_r\}\subseteq\{1,\ldots,7\}$, we write
\[
[i_1\cdots i_r]
=
\{x_{i_1},\ldots,x_{i_r}\}
\qquad\text{and}\qquad
x_{i_1\cdots i_r}
=
x_{i_1}\cdots x_{i_r}.
\]
In particular, the notation $[i_1\cdots i_r]$ refers to a set of
vertices, whereas $x_{i_1\cdots i_r}$ denotes the corresponding
squarefree monomial.

\subsection{The clutter is not $2$-colorable}\label{non-2-coloring}

Let $\mathcal C$ be the clutter on the vertex set
\[
V(\mathcal C)=\{x_1,\ldots,x_7\}
\]
whose edge set is
\begin{align*}
E(\mathcal C)=\{&
[1457],[236],[123],[245],[124],[256],\\
&[345],[346],[135],[146],[156]\}.
\end{align*}

Thus, $\mathcal C$ has eleven edges: one edge of cardinality four
and ten edges of cardinality three.

The edge ideal of $\mathcal C$ is
\begin{align*}
I=I(\mathcal C)=(&x_{1457},x_{236},x_{123},x_{245},x_{124},
x_{256},\\
&x_{345},x_{346},x_{135},x_{146},x_{156}).
\end{align*}

We first determine the independence number of $\mathcal C$.

Recall that a subset $A\subseteq V(\mathcal C)$ is independent if
it does not contain any edge of $\mathcal C$.

Among the three-element subsets of $\{1,\ldots,6\}$, the ten
subsets that are not edges of $\mathcal C$ are precisely
\[
\begin{split}
\mathcal T=\{&
[125],[126],[134],[136],[145],\\
&[234],[235],[246],[356],[456]\}.
\end{split}
\]
Indeed, the other ten three-element subsets of
$\{1,\ldots,6\}$ are exactly the ten three-element edges
\[
[236],[123],[245],[124],[256],
[345],[346],[135],[146],[156].
\]

Consequently, an independent four-element subset containing
$x_7$ must be obtained by adjoining $x_7$ to one of the
members of $\mathcal T$. However, the set $[1457]$ is an edge
of $\mathcal C$. Therefore, the independent four-element subsets
containing $x_7$ are exactly
\begin{align*}
\mathcal Q=\{&
[1257],[1267],[1347],[1367],[2347],\\
&[2357],[2467],[3567],[4567]\}.
\end{align*}

On the other hand, no four-element subset of
$\{x_1,\ldots,x_6\}$ is independent. Indeed, every such subset
contains at least one of the ten three-element edges listed
above. Hence, the independent four-element subsets of
$V(\mathcal C)$ are precisely the members of $\mathcal Q$.

Moreover, no five-element subset of $V(\mathcal C)$ is
independent. To see this, observe that every five-element
subset of $V(\mathcal C)$ contains at least four vertices
from $\{x_1,\ldots,x_6\}$. Every four-element subset of
$\{x_1,\ldots,x_6\}$ contains one of the ten three-element
edges of $\mathcal C$. Thus, every five-element subset
contains an edge of $\mathcal C$. 
It follows that the independence number of $\mathcal C$ is
\[
\boxed{\alpha(\mathcal C)=4.}
\]

The following table records the complements of the independent
four-element subsets. Each complement is an edge of
$\mathcal C$.

\begin{center}
\begin{tabular}{c|c}
Independent four-element set & Complement in $V(\mathcal C)$\\
\hline
$[1257]$ & $[346]$\\
$[1267]$ & $[345]$\\
$[1347]$ & $[256]$\\
$[1367]$ & $[245]$\\
$[2347]$ & $[156]$\\
$[2357]$ & $[146]$\\
$[2467]$ & $[135]$\\
$[3567]$ & $[124]$\\
$[4567]$ & $[123]$
\end{tabular}
\end{center}

We now show that $\mathcal C$ is not $2$-colorable.

Suppose, to the contrary, that $V(\mathcal C)$ can be partitioned
into two independent sets. Since there are seven vertices,
at least one of the two independent sets must have at least
four vertices. Since $\alpha(\mathcal C)=4$, that set must
have exactly four vertices. It must therefore be one of the
members of $\mathcal Q$.

But the complement of every member of $\mathcal Q$ is an
edge of $\mathcal C$, as shown in the preceding table.
Consequently, the other color class would contain an edge,
contrary to the assumption that it is independent.

Therefore,
\[
\boxed{\chi(\mathcal C)\geq 3.}
\]
In particular, $\mathcal C$ is not $2$-colorable.

For later use, we also record the maximal independent sets
of $\mathcal C$. A direct examination of the independent
subsets gives
\[
\boxed{
\mathcal M_{\max}(\mathcal C)
=
\{[145]\}\cup\mathcal Q.
}
\]
Thus, there are exactly ten maximal independent sets: one
of cardinality three, namely $[145]$, and the nine
four-element sets in $\mathcal Q$.

Recall that the complements of the maximal independent sets
are precisely the minimal vertex covers of a clutter.
Therefore, the minimal vertex covers of $\mathcal C$ are
the complements of the ten sets displayed above.

\begin{figure}[ht] 
\centering
\begin{tikzpicture}[
    vertex/.style={circle,fill=black,inner sep=2pt},
    edge/.style={thick,gray!70},
    special/.style={very thick,red},
    arrow/.style={->,>=stealth,thick},
    every node/.style={font=\small}
]


\node[font=\bfseries] at (-0.8,2.7)
{Six-vertex triangulation of $\mathbb{RP}^2$};
\begin{scope}[xshift=-.5cm]
\coordinate (A) at (90:2);
\coordinate (B) at (30:2);
\coordinate (C) at (-30:2);
\coordinate (D) at (-90:2);
\coordinate (E) at (-150:2);
\coordinate (F) at (150:2);

\coordinate (v1) at (90:0.8);
\coordinate (v4) at (-30:0.8);
\coordinate (v5) at (-150:0.8);

\fill[blue!15] (v1)--(v4)--(v5)--cycle;
\draw (v1)--(v4)--(v5)--cycle;

\draw (A)--(v1)--(B);
\draw (B)--(v4)--(C);
\draw (v4)--(D)--(v5);
\draw (E)--(v5)--(F);
\draw (F)--(v1);

\draw[orange,very thick, dashed] (A)--(B) (D)--(E);
\draw[green!60!black,very thick, dotted] (B)--(C) (E)--(F);
\draw[blue,very thick, dashdotted] (C)--(D) (F)--(A);

\foreach \v/\lab/\pos in {
    A/6/above,
    B/3/above right,
    C/2/below right,
    D/6/below,
    E/3/below left,
    F/2/above left,
    v1/1/below,
    v4/4/right,
    v5/5/left
}{
    \node[vertex,label=\pos:$\lab$] at (\v) {};
}
\end{scope}


\draw[arrow] (2,0)--(3.2,0);
\node[above] at (2.6,0) {Cone};


\node[font=\bfseries] at (6.1,2.7)
{Adding the apex vertex $7$};

\coordinate (P) at (4.7,0.5);
\coordinate (Q) at (7.5,0.5);
\coordinate (R) at (6.1,-1.3);
\coordinate (S) at (6.1,1.9);

\fill[blue!15] (P)--(Q)--(S)--cycle;
\fill[green!15] (P)--(R)--(S)--cycle;
\fill[purple!15] (Q)--(R)--(S)--cycle;

\draw[thick] (P)--(Q)--(R)--cycle;
\draw[thick] (P)--(S)--(Q);
\draw[thick] (S)--(R);
\draw[thick] (P)--(R);

\node[vertex] at (P) {};
\node[vertex] at (Q) {};
\node[vertex] at (R) {};
\node[vertex] at (S) {};

\node[left] at (P) {$i$};
\node[right] at (Q) {$j$};
\node[below] at (R) {$k$};
\node[above] at (S) {$7$};

\node at (6.1,-1.95)
{$[ijk]\longmapsto[ijk7]$};

\node[draw,rounded corners,align=center,
      inner sep=5pt,font=\scriptsize]
at (6.1,-3.1)
{
$\begin{aligned}
&[1257], [1267], [1347],\\
&[1367], [2347], [2357],\\
&[2467], [3567], [4567].
\end{aligned}$
};

\end{tikzpicture}

\caption{Schematic illustration of the independence complex
of $C$. Starting with the six-vertex triangulation of
$\mathbb{RP}^2$, we cone over the nine triangular faces
other than $[145]$, introducing the apex vertex $7$.}
\label{fig:independence-complex}
\end{figure}
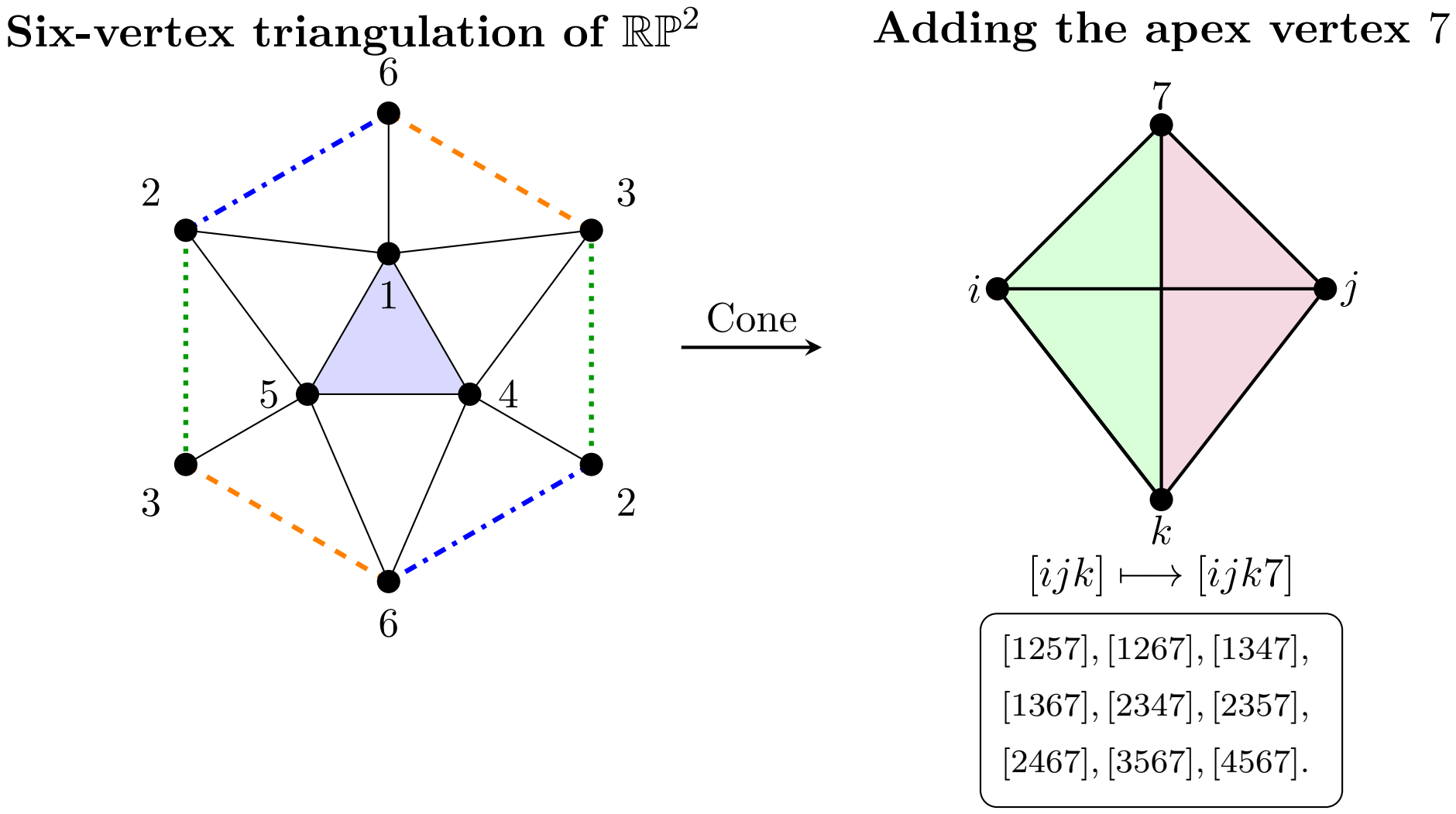

We note that topologically, the independent sets of $\mathcal C$ 
form a simplicial complex. In particular this complex is constructed 
by taking a standard 6-vertex triangulation of $\mathbb{RP}^2$, and adding 
a cone apex, vertex 7, to the 9 triangles (now tetrahedra) that are not 
the triangle $[145]$; see Figure~\ref{fig:independence-complex}.

\subsection{Failure of persistence for the edge ideal} \label{non-persistence}

Using Macaulay2 \cite{GS}, we detect that  the edge ideal $I=I(\mathcal C)$ does not
satisfy the persistence property. In fact, we have 
\[
\m\in\Ass(R/I^2)
\qquad\text{but}\qquad
\m\notin\Ass(R/I^3).
\]
This will imply that $\Ass(R/I^2)\not\subseteq\Ass(R/I^3),$ which establishes the failure of persistence.
Thus, the edge ideal $I=I(\mathcal C)$ does not satisfy the
persistence property. In addition,  we established  that  $\chi(\mathcal C)\geq 3,$ 
so $\mathcal C$ is not $2$-colorable.

Consequently, $\mathcal C$ is a non-$2$-colorable clutter
whose edge ideal fails the persistence property. This
provides a counterexample to Conjecture~\ref{4.95}.


\section{Preservation of non-$2$-colorability under expansion} \label{Section 4}

We first recall the definition of the expansion operation on
monomial ideals, as introduced in \cite{BH}, and use it to
define the expansion of a clutter.

Let $K$ be a field and let
\[
R=K[x_1,\ldots,x_n]
\]
be a polynomial ring over $K$. Fix an ordered $n$-tuple
of positive integers
\[
\mathbf{i}=(i_1,\ldots,i_n).
\]
Consider the polynomial ring
\[
R^{\mathbf{i}}
=
K[x_{11},\ldots,x_{1i_1},\ldots,
x_{n1},\ldots,x_{ni_n}]
\]
and, for each $j=1,\ldots,n$, let
\[
\mathfrak p_j=(x_{j1},\ldots,x_{ji_j})
\subseteq R^{\mathbf{i}}.
\]

Suppose that $I\subseteq R$ is a monomial ideal with minimal
monomial generating set
\[
G(I)=
\{\mathbf{x}^{\mathbf a_1},\ldots,
\mathbf{x}^{\mathbf a_m}\},
\]
where
\[
\mathbf{x}^{\mathbf a_k}
=x_1^{a_k(1)}\cdots x_n^{a_k(n)}.
\]
The expansion of $I$ with respect to $\mathbf{i}$,
denoted by $I^{\mathbf{i}}$, is the monomial ideal of
$R^{\mathbf{i}}$ defined by
\[
I^{\mathbf{i}}
=
\sum_{k=1}^{m}
\mathfrak p_1^{a_k(1)}
\cdots
\mathfrak p_n^{a_k(n)}.
\]

Now, let $\mathcal C$ be a clutter with vertex set
\[
V(\mathcal C)=\{x_1,\ldots,x_n\}
\]
and edge ideal $I(\mathcal C)$. We define the
\emph{expansion of $\mathcal C$ with respect to
$\mathbf{i}$}, denoted by $\mathcal C^{\mathbf{i}}$,
as the clutter whose vertex set is
\[
V(\mathcal C^{\mathbf{i}})
=
\{x_{jk}:1\leq j\leq n,\ 1\leq k\leq i_j\}
\]
and whose edge set consists of all subsets of the form
\[
\{x_{j_1k_1},\ldots,x_{j_rk_r}\},
\]
where
\[
\{x_{j_1},\ldots,x_{j_r}\}\in E(\mathcal C)
\]
and
\[
1\leq k_\ell\leq i_{j_\ell}
\qquad\text{for all }\ell=1,\ldots,r.
\]
In particular, the edge ideal of $\mathcal C^{\mathbf{i}}$
is precisely the expansion of the edge ideal of
$\mathcal C$; that is,
\[
I(\mathcal C^{\mathbf{i}})
=
I(\mathcal C)^{\mathbf{i}}.
\]

To see an example, consider the clutter $\mathcal C$ with vertex set
\[
V(\mathcal C)=\{x_1,x_2,x_3\}
\]
and edge set
\[
E(\mathcal C)=
\big\{
\{x_1,x_2\},
\{x_2,x_3\},
\{x_1,x_3\}
\big\}.
\]
Thus, $\mathcal C$ is the triangle graph.

Take the ordered tuple
\[
\mathbf{i}=(2,1,2).
\]
Then the expanded clutter $\mathcal C^{\mathbf{i}}$
has vertex set
\[
V(\mathcal C^{\mathbf{i}})
=
\{x_{11},x_{12},x_{21},x_{31},x_{32}\}
\]
and edge set
\begin{align*}
E(\mathcal C^{\mathbf{i}})=\{&
\{x_{11},x_{21}\},
\{x_{12},x_{21}\},\\
&\{x_{21},x_{31}\},
\{x_{21},x_{32}\},\\
&\{x_{11},x_{31}\},
\{x_{11},x_{32}\},\\
&\{x_{12},x_{31}\},
\{x_{12},x_{32}\}
\}.
\end{align*}
In other words, the edge ideal of $\mathcal C^{\mathbf{i}}$
is
\begin{align*}
I(\mathcal C^{\mathbf{i}})=(&
x_{11}x_{21},x_{12}x_{21},
x_{21}x_{31},x_{21}x_{32},\\
&x_{11}x_{31},x_{11}x_{32},
x_{12}x_{31},x_{12}x_{32}).
\end{align*}

Notice that $\mathcal C^{\mathbf{i}}$ is not
$2$-colorable. Indeed, each of the three groups
\[
\{x_{11},x_{12}\},\qquad
\{x_{21}\},\qquad
\{x_{31},x_{32}\}
\]
must be monochromatic in any $2$-coloring, since there
are no edges within any of these groups. However, every
vertex in one group is adjacent to every vertex in each
of the other two groups. Consequently, three distinct
colors would be required.


We establish the following proposition, which shows that
the expansion operation preserves the non-$2$-colorability
of a clutter.

\begin{proposition}\label{Pro.1}
Let $\mathcal C$ be a clutter that is non-$2$-colorable.
Then every expansion of $\mathcal C$ is non-$2$-colorable.
\end{proposition}

\begin{proof}
Let $V(\mathcal C)=\{x_1,\ldots,x_n\}$ and let $\mathbf{i}=(i_1,\ldots,i_n)$ be an arbitrary ordered $n$-tuple of positive integers. 
Suppose, on  the contrary, that the expanded clutter
$\mathcal C^{\mathbf{i}}$ is $2$-colorable. This implies that  there
exists a partition  $V(\mathcal C^{\mathbf{i}})=V_1\cup V_2$ such that neither $V_1$ nor $V_2$ contains an edge of
$\mathcal C^{\mathbf{i}}$.  For each $j=1,\ldots,n$, select the vertex $x_{j1}$
from the group  $\{x_{j1},\ldots,x_{ji_j}\}.$ Define
\[
W_1=\{x_j:x_{j1}\in V_1\}
\]
and
\[
W_2=\{x_j:x_{j1}\in V_2\}.
\]
Clearly,
\[
V(\mathcal C)=W_1\cup W_2
\qquad\text{and}\qquad
W_1\cap W_2=\emptyset.
\]
We claim that neither $W_1$ nor $W_2$ contains an edge
of $\mathcal C$. Indeed, suppose that an edge $F=\{x_{j_1},\ldots,x_{j_r}\} \in E(\mathcal C)$ 
is contained in $W_1$. By the definition of expansion, $F'=\{x_{j_11},\ldots,x_{j_r1}\}$ 
is an edge of $\mathcal C^{\mathbf{i}}$. Moreover,
since $F\subseteq W_1$, we have $F'\subseteq V_1$,
contradicting the fact that $V_1$ is independent in
$\mathcal C^{\mathbf{i}}$.

The same argument applies to $W_2$. Hence, $V(\mathcal C)=W_1\cup W_2$ is a partition into two independent sets. This
contradicts the assumption that $\mathcal C$ is not
$2$-colorable. Therefore, $\mathcal C^{\mathbf{i}}$ is not $2$-colorable, as desired.
\end{proof}

We conclude this paper with the  theorem below.  To formulate it, we first recall the following result. 

\begin{lemma} (\cite[Lemma 2.9]{NKH}) \label{Lem.1}
 Let $I \subset R=K[x_1, \ldots, x_n]$ be a monomial ideal. Then $I$ has the persistence property if and only if $I^\mathbf{i}$  has.
 \end{lemma}

\begin{theorem} \label{Th.1}
For every integer $n\geq 7$, there exists a clutter
with exactly $n$ vertices that is non-$2$-colorable and its edge ideal does not satisfy the persistence property.
\end{theorem}

\begin{proof}
Let $\mathcal C$ be the clutter on seven vertices
constructed above, which is not $2$-colorable. For an arbitrary integer $n\geq 7$, consider the
expansion of $\mathcal C$ with respect to the ordered
tuple
\[
\mathbf{i}=(1,1,1,1,1,1,n-6).
\]
Since the original clutter has seven vertices, the
expanded clutter has
\[
1+1+1+1+1+1+(n-6)=n
\]
vertices. By the preceding proposition, every expansion of a
non-$2$-colorable clutter is not $2$-colorable.
Consequently, the clutter
\[
\mathcal C^{\mathbf{i}}=\mathcal C^{(1,1,1,1,1,1,n-6)}
\]
has exactly $n$ vertices and is not $2$-colorable.  On the other hand, since $I(\mathcal{C})$ does not satisfy the persistence property, 
it follows from Lemma \ref{Lem.1} that $I(\mathcal C^{\mathbf{i}})=I(\mathcal C)^{\mathbf{i}}$ does not satisfy the persistence property as well. 
This completes the proof.
\end{proof}


\bigskip
\noindent\textbf{Funding Declaration}\\ \par
The second author was supported by NSERC Discovery Grant RGPIN-2018-05004 and NSF grant DMS-2342256.

\bigskip
\noindent\textbf{Data availability statement}\\ \par
Data sharing is not applicable to this article as no datasets were generated or analysed during the current study.

\bigskip
\noindent\textbf{Disclosure statement}\\ \par
The authors declare no financial or non-financial competing interests.  

\bigskip
\noindent\textbf{AI Declaration}\\ \par
The authors declare that generative artificial intelligence (GAI) tools were used to assist with language editing, proofreading, and improving the grammar and readability of the manuscript, as well as to review and check the mathematical proofs. The authors take full responsibility for the mathematical results, the correctness of the proofs, and the entire content of the manuscript. 

\bigskip
\noindent\textbf{ORCID}\\ \\
Mehrdad Nasernejad:~~0000-0003-1073-1934\\
Stephen Stern:~0009-0004-2773-0377



  
\end{document}